\documentclass[11pt,reqno]{amsart}
\usepackage{amsmath,amssymb,amsthm,amscd}
\usepackage[margin=1.2in]{geometry}
\usepackage{enumitem,etoolbox}
\usepackage{hyperref}
\hypersetup{colorlinks=true,allcolors=blue,breaklinks=true,
 pdfauthor={Sihan Wei},
 pdftitle={Nuclear dimension of Cuntz-Pimsner algebras of one-sided subshifts}}
\makeatletter
\patchcmd{\@tocline}{\hfil\hbox to\@pnumwidth}
  {\enspace\leaders\hbox to .6em{\hss.\hss}\hfill\hbox to\@pnumwidth}
  {}{\PackageError{toc}{Could not add dotted leaders to the contents}{}}
\makeatother
\setlist[enumerate,1]{label=\textup{(\arabic*)},leftmargin=*}
\newtheorem{thm}{Theorem}[section]
\newtheorem{prop}[thm]{Proposition}
\newtheorem{lem}[thm]{Lemma}
\newtheorem{cor}[thm]{Corollary}
\theoremstyle{definition}
\newtheorem{rem}[thm]{Remark}
\newtheorem{ex}[thm]{Example}
\numberwithin{equation}{section}
\newcommand{\Z}{\mathbb Z}
\newcommand{\N}{\mathbb N}
\newcommand{\dad}{\operatorname{dad}}
\newcommand{\nd}{\dim_{\mathrm{nuc}}}
\newcommand{\Spl}{\operatorname{Spl}}
\newcommand{\OO}{\mathcal O}
\newcommand{\F}{\mathbb F}
\newcommand{\A}{\mathcal A}

\title[Nuclear dimension of subshift algebras]{Nuclear dimension of Cuntz--Pimsner C*-algebras of one-sided subshifts}
\author{Sihan Wei}
\date{2 December 2026}
\subjclass[2020]{Primary 46L05; Secondary 37B10}
\keywords{One-sided subshift, Cuntz--Pimsner algebra, nuclear dimension,
dynamic asymptotic dimension, local homeomorphism, free group boundary}
\begin{document}
\begin{abstract}
For each finite alphabet with at least two letters, we prove a uniform finite
upper bound for the nuclear dimension of the Carlsen Cuntz--Pimsner algebras
of all one-sided subshifts on that alphabet. The bound holds whenever $\sigma(X)\subseteq X$, including when $X$ contains periodic points. 

For every surjective one-sided subshift without periodic points, the
nuclear dimension is exactly one. More generally, for an aperiodic surjective
local homeomorphism of a nonempty compact zero-dimensional metrizable space,
both the dynamic asymptotic dimension of its Deaconu--Renault groupoid and
the nuclear dimension of its groupoid algebra are one. The proof uses first
visits to a clopen marker to construct two compact open subgroupoids.
\end{abstract}
\maketitle
\tableofcontents

\section{Introduction}\label{sec:intro}
Let $\A$ be a finite alphabet of cardinality $d\geq2$, let
$\N_0=\{0,1,2,\ldots\}$, and let $\sigma$ denote the left shift on
$\Sigma_d^+=\A^{\N_0}$. By a one-sided subshift we mean a nonempty closed
set $X\subseteq\Sigma_d^+$ with $\sigma(X)\subseteq X$. Write
$\OO_X$ for the Cuntz--Pimsner algebra associated to $X$ by Carlsen
\cite{Carlsen}, and $\nd$ for the nuclear dimension of Winter and
Zacharias \cite{WZ}. We ask whether $\nd(\OO_X)$ admits a bound
depending only on the alphabet, and when its value can be determined exactly.

Let $G=\F_d$ be the free group on $\A$,
let $K=\partial G$ be the boundary of its Cayley tree, and let $\beta$ be
the boundary action. Following \cite{HWlong}, put
\begin{equation}\label{eq:constants}
 a_d=\operatorname{asdim}(K,\mathcal E_\beta),\qquad
 \ell_d=\dim_{\mathrm{LTC}}(\beta).
\end{equation}
Here $a_d$ is the asymptotic dimension of the orbit coarse structure and
$\ell_d$ is the long thin covering dimension. Both numbers are finite
by \cite[Corollary~9.9]{HWlong}, applied to the free group's action on
its Cayley tree.

\begin{thm}\label{thm:main}
For every one-sided subshift $X\subseteq\A^{\N_0}$ one has
\begin{equation}\label{eq:main}
 \nd(\OO_X)\leq 5(a_d+1)(\ell_d+1)-1<\infty.
\end{equation}
\end{thm}

Theorem~\ref{thm:main} allows periodic points and includes subshifts with
$\sigma(X)\subsetneq X$. For example, if $x=w^\infty$ for a nonempty word $w$, prefixing $x$ by $w$
fixes $x$ as a point of $K$. More generally, the replacement of a prefix
$v$ by $u$ agrees on its domain with the boundary action of $uv^{-1}$.
These partial maps on words induce the spectral partial action of
Dokuchaev and Exel \cite{DE}.
Its stem map extends to an equivariant map from an enveloping space to $K$.
Every stabilizer on $K$ is trivial or infinite cyclic, so the theorem of Hirshberg and Wu
\cite[Theorem~10.2]{HWlong} requires only a uniform bound on the nuclear dimensions of the fiber
crossed products by subgroups of these stabilizers.

For the exact value we use the canonical cover of Brix and Carlsen
\cite{BC}. When $\sigma(X)=X$, its shift $\widetilde\sigma$ is a
surjective local homeomorphism, and its Deaconu--Renault groupoid
realizes $\OO_X$. We call a map $T\colon Y\to Y$ \emph{aperiodic} if
$T^k y\ne y$ for every $y\in Y$ and every $k\geq1$. In this case
there is at most one arrow of $G_T$ between any ordered pair of units. We write $\dad$ for dynamic asymptotic dimension.

\begin{thm}\label{thm:local}
Let $Y$ be a nonempty compact zero-dimensional metrizable space, and let
$T\colon Y\to Y$ be an aperiodic surjective local homeomorphism.
For its Deaconu--Renault groupoid $G_T$ one has
\[
 \dad(G_T)=\nd C_r^*(G_T)=1.
\]
\end{thm}

The cover map $\pi_X\colon\widetilde X\to X$ intertwines the shifts
by \eqref{eq:shift-factor}. Thus a periodic point of $\widetilde\sigma$ projects to a periodic point
of $\sigma$. Theorem~\ref{thm:local} applied to $\widetilde\sigma$ gives
the following corollary.

\begin{cor}\label{cor:shift}
Let $X$ be a nonempty one-sided subshift over a finite alphabet, with
$\sigma(X)=X$ and no periodic points. Then $\nd(\OO_X)=1$.
\end{cor}

Corollary~\ref{cor:shift} imposes no finiteness condition on the set
of left special elements,
$\Spl(X)=\{x\in X:|\sigma^{-1}(\{x\})|\geq2\}$.
For a one-sided Sturmian shift there is exactly one such point.
Brix \cite{Brix} described the isolated orbit in the canonical cover,
identified its ideal with the compact operators, and computed both
dimensions in Theorem~\ref{thm:local} for this cover.
For an infinite minimal subshift with finitely many left special
elements, He and Wei \cite[Theorem~5.1]{HW} obtained the same dimension
formula. Let $I$ be the ideal associated to the isolated points of the
canonical cover, and let $b$ be the number of right tail equivalence
classes containing a left special element. Then
\[
 I\cong\bigoplus_{j=1}^{b}\mathcal K,\qquad \nd(\OO_X)=1,
\]
where $\mathcal K$ denotes the compact operators on $\ell^2(\N)$.
Carlsen obtained the corresponding exact sequence
\cite[Theorem~8.18]{CarlsenPartial}. The same tail equivalence classes
enter the $K$-group computations of Carlsen and Eilers \cite{CE}.

Wei and He \cite{WH} proved the same formula for surjective aperiodic subshifts with
finitely many left special elements. In particular, their formula holds whenever
$\liminf_{n\to\infty} p_X(n)/n<\infty$, where $p_X$ denotes word complexity.
Corollary~\ref{cor:shift} answers the nuclear dimension part of
\cite[Question~3]{WH} for all surjective aperiodic subshifts.
In Example~\ref{ex:fullbranch}, every point of the subshift is left special.

In the proof of Theorem~\ref{thm:local}, fix a relatively compact open set
of arrows $K\subseteq G_T$. A clopen marker determines a cover of the unit
space by two clopen sets. If $(x,p-q,y)\in K$ has both endpoints in one
member of the cover, the forward orbits of $x$ and $y$ reach the same
marker point at prescribed first visit times. The difference of these
times is $p-q$, so the intermediate visit times cancel under composition. The resulting
compact open subgroupoids give $\dad(G_T)\leq1$. The lower bound follows
by showing that the groupoid algebra is not AF.

Section~\ref{sec:general} proves Theorem~\ref{thm:main}.
Section~\ref{sec:prelim} describes the groupoid of the canonical cover. We construct the two clopen sets in
Section~\ref{sec:upper} and obtain the lower bound and the subshift
formula in Section~\ref{sec:algebra}.

\section{A uniform bound over a fixed alphabet}\label{sec:general}
We use the nuclear dimension of Winter and Zacharias
\cite[Definition~2.1]{WZ}. For a $C^*$-algebra $A$, the inequality
$\nd(A)\leq n$ means that for each finite set $\mathcal F\subset A$ and
each $\varepsilon>0$ there exist finite-dimensional $C^*$-algebras
$F_0,\ldots,F_n$, a completely positive contraction
$\psi\colon A\to\bigoplus_{j=0}^n F_j$, and completely positive
contractive order zero maps $\varphi_j\colon F_j\to A$ such that
\[
 \left\|a-\sum_{j=0}^{n}\varphi_j(\psi_j(a))\right\|<\varepsilon
 \quad(a\in\mathcal F),
\]
where $\psi_j$ is the $j$th coordinate of $\psi$. An order zero map
sends positive elements $a,b$ with $ab=0$ to elements whose product
is zero. A completely positive contraction is a linear map of norm at
most one whose matrix amplifications are positive at every matrix size.

Since
$K$ is compact, the controlled sets of its orbit coarse structure are
the subsets of
$\{(g\omega,\omega):\omega\in K,\ g\in L\}$ for finite $L\subseteq G$.
For the long thin covering dimension of $\beta$ we use
\cite[Definition~5.1]{HWlong}. The two dimensions in \eqref{eq:constants}
are independent of $X$. To apply the estimate with coefficients, we first
construct a $G$-space over $K$ from the admissible prefixes in $X$.

\subsection{The spectral partial action and its enveloping space}\label{sec:global}

Let $e$ denote the identity of $G$. We identify the power set of $G$ with
$\{0,1\}^G$ via characteristic functions and give it the product topology.
Left translation sends $\xi\subseteq G$ to $g\xi=\{gh:h\in\xi\}$.
The canonical diagonal is the commutative algebra of bounded functions
on $X$ generated by the characteristic functions of the sets
\[
 C(u,v)=\{v x\in X:u x\in X\},\qquad u,v\in G^+,
\]
where $G^+$ is the monoid of finite words on $\A$, including $e$, and
$x$ ranges over $X$. In the model of Dokuchaev and Exel, the spectrum
of this diagonal is a compact subspace $\Omega_X\subseteq\{0,1\}^G$, all of
whose elements contain $e$. For $g\in G$ put
$\Omega_g=\{\xi\in\Omega_X:g\in\xi\}$. The spectral partial action is
\begin{equation}\label{eq:partial}
 \theta_g:\Omega_{g^{-1}}\longrightarrow\Omega_g,
 \qquad \theta_g(\xi)=g\xi .
\end{equation}
The sets $\Omega_g$ are clopen. The associated partial transformation
groupoid has reduced $C^*$-algebra $\OO_X$
\cite[Proposition~8.4 and Theorems~9.5 and~10.2]{DE}.

For $x\in X$ and $n\geq0$, let $x_{[0,n)}$ denote its prefix of length
$n$. For every $\xi\in\Omega_X$ there is a unique $x\in X$ such that
\begin{equation}\label{eq:prefix}
 \xi\cap G^+=\{x_{[0,n)}:n\geq0\}
\end{equation}
by \cite[Proposition~7.13]{DE}. This $x$ is the \emph{stem}, denoted
by $s(\xi)$. For a finite positive word $v$, the preimage under $s$
of the cylinder of points beginning with $v$ is $\Omega_v$, by
\eqref{eq:prefix}. Thus $s:\Omega_X\to X$ is continuous.

Identify $K$ with the infinite reduced words in $\A\cup\A^{-1}$.
Cylinders form a basis for its topology, so the inclusion $X\subset K$
is continuous. We use $s$ also for its composition with this inclusion.
For $g$ with nonempty partial domain, write its reduced form as
$uv^{-1}$ with $u,v\in G^+$, allowing empty words. If
$\xi\in\Omega_{g^{-1}}$, equivariance for the partial action on words
\cite[Proposition~8.6]{DE} says that $s(\xi)=v x'$ and
$s(\theta_g\xi)=u x'$ for some tail $x'$. Cancellation of $v^{-1}v$
in the boundary action therefore gives
\begin{equation}\label{eq:stem}
 s(\theta_g\xi)=g\,s(\xi)
 \qquad(\xi\in\Omega_{g^{-1}}).
\end{equation}
The stem map extends to the union of the translates of $\Omega_X$, as follows.

\begin{prop}\label{prop:global}
Set $Z=\bigcup_{g\in G}g\Omega_X\subseteq\{0,1\}^G$, with the subspace
topology. Then $Z$ is locally compact, metrizable, and zero-dimensional.
The map $s$ extends to a continuous $G$-equivariant map
$\Phi:Z\to K$. For $p=1_{\Omega_X}\in C_0(Z)$, there is a full corner
identification
\begin{equation}\label{eq:corner}
 \OO_X\cong p\bigl(C_0(Z)\rtimes_r G\bigr)p .
\end{equation}
\end{prop}

\begin{proof}
The left translation action of $G$ preserves $Z$. We claim that
\begin{equation}\label{eq:spectral-slice}
 \Omega_X=\{\eta\in Z:e\in\eta\}.
\end{equation}
The forward inclusion follows from the definition of the spectrum
model. Conversely, if $e\in\eta=g\xi$ for $\xi\in\Omega_X$, then
$g^{-1}\in\xi$ and \eqref{eq:partial} gives $\eta=\theta_g\xi\in\Omega_X$.
Thus $\Omega_X$ is compact and open in $Z$. Its translates form an open
cover of $Z$ by compact sets. Countability of $G$ makes $\{0,1\}^G$
metrizable and second countable, and its clopen cylinders restrict to
a clopen basis of $Z$.

Define $\Phi(g\xi)=g\,s(\xi)$ for $\xi\in\Omega_X$. If
$g\xi=h\eta$ with $\eta\in\Omega_X$, put $k=h^{-1}g$. Then
$e\in\eta=k\xi$ implies $k^{-1}\in\xi$. By \eqref{eq:stem},
$s(\eta)=k\,s(\xi)$, so that $h\,s(\eta)=g\,s(\xi)$.
This proves well-definedness. On the open set $g\Omega_X$ the map is
the composition of translation by $g^{-1}$, the stem map, and
translation by $g$ on $K$. It is therefore continuous. The formula
$\Phi(hg\xi)=hg\,s(\xi)$ gives equivariance.

Write $\mathcal G=G\ltimes Z$ with arrows $(g,z):z\to gz$, and
let $\mathcal H=\mathcal G|_{\Omega_X}$. Its arrows have the form
$(g,\xi)$ with both $\xi$ and $g\xi$ in $\Omega_X$. For
$\xi\in\Omega_X$, equation~\eqref{eq:spectral-slice} says that the latter
condition is precisely $g^{-1}\in\xi$. Thus $\mathcal H$ is the partial
transformation groupoid of \eqref{eq:partial}, including its topology
on each clopen domain. In particular
$C_r^*(\mathcal H)\cong\OO_X$ \cite[Theorems~10.2 and~14.2]{DE}.

For $f\in C_c(\mathcal G)$,
convolution by the unit-space projection $p$ on the two sides gives
\[
 (pfp)(\gamma)=1_{\Omega_X}(r(\gamma))f(\gamma)
                         1_{\Omega_X}(s(\gamma)).
\]
Here $r,s$ denote groupoid range and source. Since $\Omega_X$ is clopen,
extension by zero identifies $C_c(\mathcal H)$ with $pC_c(\mathcal G)p$.
Let $f\in C_c(\mathcal H)$ and denote its extension by $\bar f$. For
$w\in\Omega_X$, set $\mathcal G_w=s^{-1}(w)$ and
$\mathcal H_w=\{\gamma\in\mathcal G_w:r(\gamma)\in\Omega_X\}$.
The regular representation $\lambda^{\mathcal G}_w$ satisfies
\[
 \lambda^{\mathcal G}_w(\bar f)=\lambda^{\mathcal H}_w(f)\oplus0
 \quad\text{on }\ell^2(\mathcal H_w)\oplus
                       \ell^2(\mathcal G_w\setminus\mathcal H_w).
\]
Indeed, an entry of its convolution matrix at $(\gamma,\eta)$ is
$\bar f(\gamma\eta^{-1})$, which vanishes unless both ranges lie in
$\Omega_X$. For any $z\in Z$, choose an arrow $\tau:z\to w$ with
$w\in\Omega_X$. The bijection $\gamma\mapsto\gamma\tau$ from
$\mathcal G_w$ to $\mathcal G_z$ preserves these matrix entries, since
$(\gamma\tau)(\eta\tau)^{-1}=\gamma\eta^{-1}$. Taking suprema over
units gives $\|\bar f\|_{C_r^*(\mathcal G)}=\|f\|_{C_r^*(\mathcal H)}$.
Completion and the identification
$C_r^*(G\ltimes Z)=C_0(Z)\rtimes_rG$ yield \eqref{eq:corner}.

To see fullness, write $J$ for the ideal generated by $p$. The canonical
multiplier unitaries $u_g$ give $u_gpu_g^*=1_{g\Omega_X}\in J$.
The ideal $J\cap C_0(Z)$ therefore has empty common zero set, because
the $g\Omega_X$ cover $Z$. Hence $C_0(Z)\subseteq J$. Multiplying by
the $u_g$ shows that $J$ contains every finite crossed-product sum,
and these sums are dense.

\end{proof}

\subsection{Boundary stabilizers and the dimension bound}\label{sec:proof}

Put $B=C_0(Z)$ and write $\alpha_g(b)(z)=b(g^{-1}z)$. The map
$\Phi$ in Proposition~\ref{prop:global} makes $B$ an algebra over the
compact space $K$. Explicitly, the structure homomorphism is
\[
 C(K)\longrightarrow M(B)=C_b(Z),\qquad f\longmapsto f\circ\Phi.
\]
It is unital and hence nondegenerate. The resulting multiplication is
$(f\cdot b)(z)=f(\Phi(z))b(z)$. Writing also
$\beta_g(f)(\omega)=f(g^{-1}\omega)$, we obtain
\[
 \alpha_g(f\cdot b)(z)
   =f(\Phi(g^{-1}z))b(g^{-1}z)
   =\beta_g(f)(\Phi(z))\alpha_g(b)(z).
\]
This is the compatibility required in \cite[Theorem~10.2]{HWlong}.
Its bound involves the nuclear dimensions of the fiber crossed products
by subgroups of the boundary stabilizers. For $\omega\in K$, put $Z_\omega=\Phi^{-1}(\{\omega\})$ and
$G_\omega=\{g\in G:g\omega=\omega\}$.

\begin{lem}\label{lem:fibers}
For $\omega\in K$, let $G_\omega$ be its stabilizer. The fiber $B_\omega$
is canonically $C_0(Z_\omega)$, with its induced $G_\omega$-action.
For every subgroup $H\leq G_\omega$,
\begin{equation}\label{eq:fiber-bound}
 \nd(B_\omega\rtimes H)\leq4 .
\end{equation}
\end{lem}

\begin{proof}
The fiber is the quotient of $B$ by the closed ideal generated by
$\{(f\circ\Phi)b:f(\omega)=0,\ b\in B\}$. The common zero set of this
ideal is $Z_\omega$: if $\Phi(z)\ne\omega$, choose $f\in C(K)$ with
$f(\omega)=0$, $f(\Phi(z))=1$, and $b\in C_c(Z)$ with $b(z)=1$.
The ideal is therefore $C_0(Z\setminus Z_\omega)$, and restriction
identifies the quotient with $C_0(Z_\omega)$. Indeed, restriction onto
this closed subspace is surjective: functions in $C_0(Z_\omega)$ extend
by Tietze's theorem on the one-point compactification $Z^+$ after
assigning value zero at infinity. Here $Z_\omega\cup\{\infty\}$ is
closed in $Z^+$. The identification
intertwines $G_\omega$ because $\Phi$ is equivariant. An empty fiber
contributes the zero algebra.

To determine $G_\omega$, fix the ray $(v_n)_{n\geq0}$ in the Cayley
tree from $e$ to $\omega$. If $g\in G_\omega$, the rays $(gv_n)$ and
$(v_n)$ have a common tail. Thus there are $i,j\geq0$ such that
$gv_{i+m}=v_{j+m}$ for every $m\geq0$. Setting $k(g)=j-i$ gives
$gv_n=v_{n+k(g)}$ for $n\geq i$. The integer is unique because the
vertices of a ray are distinct. For $g,h\in G_\omega$ and $n$
sufficiently large for both translations, we obtain
\[
 ghv_n=g v_{n+k(h)}=v_{n+k(h)+k(g)}.
\]
Uniqueness gives $k(gh)=k(g)+k(h)$.
If $k(g)=0$, then $g$ fixes a vertex. Left translation on the vertices
is free, so $g=e$. Hence $G_\omega$ embeds in $\Z$.

The closed subspace $Z_\omega$ is locally compact, metrizable and
zero-dimensional. For $H=\{e\}$, the fiber crossed product is $C_0(Z_\omega)$ itself, and the commutative dimension formula
\cite[Proposition~2.4]{WZ} gives \eqref{eq:fiber-bound}. Every nontrivial
$H\leq G_\omega$ is infinite cyclic. A generator acts by a homeomorphism
of $Z_\omega$, since $\Phi(hz)=h\omega=\omega$ for $h\in H$ and
$z\in Z_\omega$. Choosing the generator identifies the induced
action with a $\Z$-action, including when it has periodic points.
For a locally compact metrizable space $V$ of dimension
$m<\infty$ and a homeomorphism $t$ of $V$, Hirshberg and Wu prove
\[
 \nd\bigl(C_0(V)\rtimes_t\Z\bigr)\leq 2m^2+6m+4
 \qquad\text{\cite[Theorem~5.1]{HWhomeo}}.
\]
Taking $V=Z_\omega$ and $m=0$ proves \eqref{eq:fiber-bound} uniformly
over $\omega$ and $H$.
\end{proof}

\begin{proof}[Proof of Theorem~\ref{thm:main}]
The equivariance of $\Phi$ in Proposition~\ref{prop:global} makes the
actions on $B$ and $C(K)$ compatible. The base $K$ is compact, metrizable and
zero-dimensional, and $G$ is countable and discrete. In the notation
of \cite[Theorem~10.2]{HWlong}, Lemma~\ref{lem:fibers} gives
\[
 d_{\mathrm{stab}}=
 \sup_{\omega\in K,\ H\leq G_\omega}\nd(B_\omega\rtimes H)\leq4.
\]
Applying that theorem to the full crossed product gives
\[
 \nd(B\rtimes G)+1
 \leq(a_d+1)(\ell_d+1)(d_{\mathrm{stab}}+1)
 \leq5(a_d+1)(\ell_d+1).
\]
The regular quotient $B\rtimes G\twoheadrightarrow B\rtimes_r G$
and the corner in \eqref{eq:corner} give
\[
 \nd(\OO_X)
 =\nd\bigl(p(B\rtimes_r G)p\bigr)
 \leq\nd(B\rtimes_r G)
 \leq\nd(B\rtimes G)
\]
by the permanence properties in \cite[Section~2]{WZ}.
Subtracting one from the preceding bound proves \eqref{eq:main}.
\end{proof}

\section{The canonical cover and its groupoid}\label{sec:prelim}
For a surjective subshift $X$, the shift on its canonical cover is a
local homeomorphism. The estimate of Guentner, Willett and Yu bounds
the nuclear dimension of $\OO_X$ in terms of the dynamic asymptotic
dimension of this cover groupoid when the groupoid is principal.

A compact metrizable space has covering dimension zero precisely when
it has a base of clopen sets. For a continuous map $T$, a \emph{branch point}
is a point $y$ with $|T^{-1}(\{y\})|\geq2$. A point $y$ is periodic if
$T^k y=y$ for some $k\geq1$, and the system is minimal if the forward
orbit of every point is dense. For $j\geq0$ we write $T^{-j}F$ for
the inverse image of $F$ under $T^j$.

For a continuous surjection $T\colon Y\to Y$, the \emph{natural extension} is
the space $\widehat Y$ of all two-sided orbits, with its shift,
\begin{equation}\label{eq:natural-extension}
 \widehat Y=\{(y_j)_{j\in\Z}\in Y^\Z:T y_j=y_{j+1}\ (j\in\Z)\},
 \qquad (\widehat T\widehat y)_j=y_{j+1}.
\end{equation}
This extension is used in Lemma~\ref{lem:marker}. There a \emph{clopen
marker} is a clopen set $F$ such that successive visits of a forward
orbit to $F$ are separated by a prescribed number of iterates and
every forward orbit visits $F$ within a uniform number of iterates.
For the comparison in Remark~\ref{rem:borel}, an
$r$-\emph{forward-independent hitting set} is a set $F$ such that for every
$x\in Y$ there exists $k\geq1$ with $T^kx\in F$, and $F\cap T^{-j}F=\varnothing$ for
$1\leq j\leq r$ \cite{GH}. The graph of $T$ in that remark is the
undirected graph with vertex set $Y$ and edges $\{y,Ty\}$. We give
each edge length one and write $\rho$ for shortest-path distance,
with value $\infty$ between different components.

\subsection{The Deaconu--Renault groupoid}\label{subsec:groupoid}

Let $Y$ be a compact metrizable space. A continuous map $T\colon Y\to Y$
is a local homeomorphism if every point has an open neighborhood on which
$T$ restricts to a homeomorphism onto an open subset of $Y$. Throughout,
$T^0$ denotes the identity. For such a $T$, its Deaconu--Renault
groupoid is
\[
 G_T=\{(x,m,y)\in Y\times\Z\times Y:
   T^p x=T^q y\text{ for some }p,q\in\N_0\text{ with }m=p-q\}.
\]
Its range and source maps are $r(x,m,y)=x$ and $s(x,m,y)=y$. The
product and inverse are
\[
 (x,m,y)(y,n,z)=(x,m+n,z),\qquad (x,m,y)^{-1}=(y,-m,x).
\]
We identify $Y$ with the unit space by $x\mapsto(x,0,x)$. We use the
integer cocycle $c\colon G_T\to\Z$, $c(x,m,y)=m$. Thus
$c(gh)=c(g)+c(h)$ for composable arrows. It is continuous because
it is constant on the basic open sets below.

We use the groupoid topology described in \cite{Deaconu,Sims}.
For $p,q\in\N_0$, let $V,W\subset Y$ be open sets on which $T^p,T^q$,
respectively, are homeomorphisms onto the same open set. Then
\[
 Z(V,p,q,W)=\{(x,p-q,y):x\in V,\ y\in W,\ T^p x=T^q y\}
\]
is an open bisection, meaning that $r$ and $s$ map it homeomorphically
onto $V$ and $W$, respectively. These bisections form a base of a locally
compact Hausdorff topology on $G_T$. The groupoid is \'etale, meaning that its source and range maps are local homeomorphisms. For each $p,q$ we write
\begin{equation}\label{eq:slice}
 D_{p,q}=\{(x,p-q,y):T^p x=T^q y\}.
\end{equation}
Applying $T$ to the equality of iterates gives
$D_{p,q}\subseteq D_{p+1,q+1}$. Thus $(p+j,q+j)$ represents the same arrow for every $j\in\N_0$.

A groupoid is \emph{principal} if every arrow with equal range and source
is a unit. For $G_T$, aperiodicity of $T$ is equivalent to principality.
Indeed, if $(x,p-q,x)$ is a nonunit, its inverse allows us to take $p>q$.
Then $T^{p-q}(T^q x)=T^q x$, so $T^q x$ is periodic. Conversely, if
$T^k y=y$ for $k\geq1$, then $(y,k,y)$ is a nonunit arrow from $y$ to itself.

In a principal groupoid, two arrows $g,h$ with the same range and source agree. Indeed, $h^{-1}g$ is a unit, whence $g=h$.

For a locally compact Hausdorff \'etale groupoid $G$, write $G^{(0)}$
for its unit space and $1_B$ for the characteristic function of a
set $B$. Let $C_c(G)$ denote the compactly
supported continuous complex-valued functions, with operations
\[
 (f*g)(\gamma)=\sum_{\eta\zeta=\gamma} f(\eta)g(\zeta),
 \qquad f^*(\gamma)=\overline{f(\gamma^{-1})}.
\]
We use $C_r^*(G)$ for its
completion in the supremum of the norms of the regular representations
on $\ell^2(s^{-1}(u))$, $u\in G^{(0)}$, and $C^*(G)$ for its full
groupoid $C^*$-algebra \cite{Sims}.

For $f\in C_c(G^{(0)})$, define $\iota(f)\in C_c(G)$ by
\[
 \iota(f)(g)=
 \begin{cases}
 f(g), & g\in G^{(0)},\\
 0,    & g\in G\setminus G^{(0)}.
 \end{cases}
\]
Convolution and involution on these functions agree with pointwise
multiplication and complex conjugation on $G^{(0)}$. In the regular
representation $\lambda_u$ at $u\in G^{(0)}$ we have
$\lambda_u(\iota(f))\delta_g=f(r(g))\delta_g$ for $g\in s^{-1}(u)$.
Thus $\|\iota(f)\|_r\leq\|f\|_\infty$, and taking $g=u$ gives
$\|\iota(f)\|_r\geq |f(u)|$ for every $u$. By density, $\iota$ extends
to an isometric $*$-homomorphism $C_0(G^{(0)})\to C_r^*(G)$.
When $G^{(0)}$ is compact, $\iota(1_{G^{(0)}})$ is the unit of $C_r^*(G)$.

On each relatively compact subset of $G_T$, one can choose both
exponents in the representations $(x,p-q,y)$ uniformly bounded.
Brix uses a finite cover by
sets with fixed exponents in the Sturmian case \cite{Brix}.

\begin{lem}\label{lem:slices}
Let $T$ be a local homeomorphism of a compact metrizable space $Y$.
Each $D_{p,q}$ is compact and open in $G_T$, and $G_T$ is second countable.
For every relatively compact $K\subseteq G_T$ there is an integer
$R\geq1$ such that
\begin{equation}\label{eq:finite-slices}
 K\subseteq\bigcup_{0\leq p,q\leq R}D_{p,q}.
\end{equation}
\end{lem}
\begin{proof}
Fix $Y,T$ as in the lemma and $p,q\in\N_0$. Let $\Delta_Y$ denote
the diagonal in $Y^2$. The set
\[
 E_{p,q}=(T^p\times T^q)^{-1}(\Delta_Y)
       =\{(x,y)\in Y^2:T^p x=T^q y\}
\]
is closed in the compact space $Y^2$, hence compact. The restriction $(r,s)\colon D_{p,q}\to E_{p,q}$ is a
continuous bijection with inverse $(x,y)\mapsto(x,p-q,y)$.

To prove continuity of the inverse, fix $(x,y)\in E_{p,q}$ and choose local
inverse branches of $T^p,T^q$ at the common image and restrict them to
the intersection of their open domains. Their images $V,W$ contain
$x,y$. On $Z(V,p,q,W)$ the endpoint map has image
$(V\times W)\cap E_{p,q}$, and its inverse there is
$(r|_{Z(V,p,q,W)})^{-1}\circ\operatorname{pr}_1$. This proves continuity
of the inverse locally at every point. The same bisections show that
$D_{p,q}$ is open. Consequently $D_{p,q}$ is a compact open subspace
homeomorphic to $E_{p,q}$.

The compact metric space $Y^2$ is second countable. Hence so are its
subspace $E_{p,q}$ and the homeomorphic space $D_{p,q}$. The union of countable bases for the countably many open
sets $D_{p,q}$ is a countable base of $G_T$.

Now let $K\subseteq G_T$ be any relatively compact set. If $K$ is empty,
take $R=1$. Otherwise, every arrow of $\overline K$ belongs to some
$D_{p,q}$ by the definition of $G_T$. Since these sets are open and
$\overline K$ is compact, finitely many of them, say
$D_{p_1,q_1},\ldots,D_{p_m,q_m}$, cover $\overline K$. Taking
$R=\max\{1,p_1,q_1,\ldots,p_m,q_m\}$ gives \eqref{eq:finite-slices}.
\end{proof}

\subsection{Dimension estimates}\label{subsec:dad}
For relatively compact $K\subseteq G_T$, Lemma~\ref{lem:slices}
bounds the exponents of individual arrows. For dynamic asymptotic
dimension we need relative compactness of the subgroupoids generated
by $K$ on members of an open cover.

Let $G$ be a locally compact Hausdorff \'etale groupoid. For
$U\subseteq G^{(0)}$ write $G|_U=r^{-1}(U)\cap s^{-1}(U)$, and for
$E\subseteq G$ write $\langle E\rangle$ for the smallest subgroupoid containing
$E$. Following \cite[Definition~5.1]{GWY}, one has $\dad(G)\leq d$ if,
for every relatively compact open set $K\subseteq G$, there exist open
$U_0,\ldots,U_d\subseteq G^{(0)}$ such that
\begin{equation}\label{eq:dad-definition}
 r(K)\cup s(K)\subseteq\bigcup_{i=0}^d U_i,\qquad
 \overline{\langle K\cap G|_{U_i}\rangle}\ \text{is compact in }G
 \quad(0\leq i\leq d).
\end{equation}
Here a relatively compact set has compact closure in $G$.
The upper bound in Section~\ref{sec:upper} will follow by exhibiting a
compact open subgroupoid containing $K\cap G|_{U_i}$ for each of two
clopen sets $U_i$.

If $G$ is second countable and principal, and both $\dim G^{(0)}$ and
$\dad(G)$ are finite, Guentner, Willett and Yu
\cite[Remark~8.5(i) and Theorem~8.6]{GWY} give
\begin{equation}\label{eq:gwy}
 \nd C_r^*(G)\leq
    \bigl(\dim G^{(0)}+1\bigr)\bigl(\dad(G)+1\bigr)-1 .
\end{equation}
Here $\dim$ denotes covering dimension. The cited remark ensures
that for second countable groupoids the compactness condition in
\eqref{eq:dad-definition} suffices for their nuclear dimension estimate. When $G^{(0)}$ is zero-dimensional, the
right-hand side of \eqref{eq:gwy} reduces to $\dad(G)$.

A separable $C^*$-algebra is approximately finite-dimensional (AF) if
it is the closure of an increasing union of finite-dimensional
$C^*$-subalgebras. In the $K$-theory
notation of \cite{RLL}, $K_0(A)$ for unital $A$ is the Grothendieck
group of stable equivalence classes of projections, and $K_1(A)$ is
the group of stable homotopy classes of unitaries. We use $[1_A]$
for the class of the unit in $K_0(A)$.

For separable $A$, Winter and Zacharias
\cite[Remark~2.2(iii)]{WZ} give the equivalence
\begin{equation}\label{eq:af}
 \nd(A)=0\quad\Longleftrightarrow\quad A\text{ is AF}.
\end{equation}
When $T$ is a homeomorphism we write $C(Y)\rtimes_\alpha\Z$ for
the crossed product generated by $C(Y)$ and a unitary $u$ satisfying
$ufu^*=\alpha(f)=f\circ T^{-1}$. In this case we will use the
following part of the Pimsner--Voiculescu exact sequence \cite{PV}.
\begin{equation}\label{eq:pv}
 K_1(C(Y)\rtimes_\alpha\Z)\xrightarrow{\partial}K_0(C(Y))
       \xrightarrow{\,1-\alpha_*\,}K_0(C(Y)).
\end{equation}
Here $\alpha_*$ is the map on $K_0$ induced by $\alpha$, and
$\partial$ is the boundary homomorphism.

\subsection{The canonical cover}\label{subsec:cover}
We recall the canonical cover $(\widetilde X,\widetilde\sigma)$
of Brix and Carlsen \cite[Section~2.1]{BC}. Its factor map
$\pi_X\colon\widetilde X\to X$ sends periodic points to periodic
points, and its groupoid has $C^*$-algebra $\OO_X$.

The language of a one-sided subshift $X$, denoted by $\mathcal L(X)$, consists of the empty word and the
finite blocks occurring in its points, and $p_X(n)=|\mathcal L(X)\cap
\mathcal A^n|$ is its word complexity. We use $x_{[j,k)}$ for the block
$x_j\cdots x_{k-1}$, and $\mu x$ for concatenation. For $x\in X$ put $P_1(x)=\{a\in\mathcal A: ax\in X\}$.
Then
\[
 \sigma^{-1}(\{x\})=\{ax:a\in P_1(x)\},\qquad
 \Spl(X)=\{x\in X:|P_1(x)|\geq2\}.
\]
Two points are right tail equivalent if $\sigma^p x=\sigma^q y$ for
some $p,q\in\N_0$ \cite[Section~3]{HW}. The associated two-sided
subshift consists of the bi-infinite words all of whose finite blocks
lie in $\mathcal L(X)$. A Sturmian subshift is the orbit closure of
a Sturmian word, a binary word with exactly $n+1$ distinct blocks
of every length $n\geq1$ \cite{Brix}.

Assume for the remainder of this subsection that $\sigma(X)=X$. Following
\cite[Section~2.1]{BC}, we describe the inverse system defining the cover.
For $z\in X$ the set of its pasts of length
at most $\ell$ is
\[
 P_{\leq\ell}(z)=\{\mu\in\textstyle\bigcup_{j=0}^{\ell}\mathcal A^j:
                                  \mu z\in X\},
\]
where $\mathcal A^0$ consists of the empty word. For $0\leq k\leq\ell$, define
\[
 x\sim_{k,\ell}x'
 \quad\Longleftrightarrow\quad
 \begin{cases}
 x_{[0,k)}=x'_{[0,k)},\\
 P_{\leq\ell}(\sigma^k x)=P_{\leq\ell}(\sigma^k x').
 \end{cases}
\]
Write $[x]_{k,\ell}$ for the class of $x$. The quotient
$X_{k,\ell}=X/{\sim_{k,\ell}}$ is finite because both the prefixes
and the subsets of $\bigcup_{j=0}^{\ell}\mathcal A^j$ take only
finitely many values. Give $X_{k,\ell}$ the discrete topology.

Order the indices by
\[
 (k,\ell)\preceq(k',\ell')
 \quad\Longleftrightarrow\quad k\leq k'\ \text{ and }\
 \ell-k\leq\ell'-k'.
\]
For comparable pairs, the bonding map $[x]_{k',\ell'}\mapsto[x]_{k,\ell}$ is well defined.
Take $x,x'\in X$ with $[x]_{k',\ell'}=[x']_{k',\ell'}$ and write
$w=x_{[k,k')}=x'_{[k,k')}$. The longer prefix determines $w$ and $x_{[0,k)}$.
For $|\mu|\leq\ell$,
\[
 \mu\in P_{\leq\ell}(\sigma^k x)
 \quad\Longleftrightarrow\quad
 \mu w\in P_{\leq\ell'}(\sigma^{k'}x),
\]
since $|\mu w|\leq\ell+k'-k\leq\ell'$. The longer past sets
for $x$ and $x'$ agree, so this equivalence gives
$P_{\leq\ell}(\sigma^k x)=P_{\leq\ell}(\sigma^k x')$.
Their length-$k$ prefixes also agree, whence
$[x]_{k,\ell}=[x']_{k,\ell}$.

The inverse limit $\widetilde X=\varprojlim X_{k,\ell}$
is compact, metrizable and zero-dimensional, as a closed subspace of a
countable product of finite discrete spaces.

For $x\in X$ put $\iota_X(x)=([x]_{k,\ell})_{k,\ell}$. Its image is dense in
$\widetilde X$. To prove this, fix a nonempty basic cylinder $C$ and
a point $\widetilde x\in C$. Suppose $C$ prescribes the coordinates
at $(k_j,\ell_j)$, $1\leq j\leq m$. For $m\geq1$, the pair
$(k,\ell)$ with $k=\max_j k_j$ and
$\ell=k+\max_j(\ell_j-k_j)$ dominates all these indices. Choose a
representative $x\in X$ of the $(k,\ell)$-coordinate of $\widetilde x$.
Compatibility of the bonding maps gives the same prescribed
coordinates for $\iota_X(x)$ and $\widetilde x$, so $\iota_X(x)\in C$.
If no coordinate is prescribed, any $x\in X$ suffices.

By \cite[Section~2.1, Lemma~2.3]{BC}, the compatible prefixes define a
continuous surjection $\pi_X\colon\widetilde X\to X$, and the shift
induces a local homeomorphism $\widetilde\sigma$ satisfying
\begin{equation}\label{eq:shift-factor}
 \pi_X\widetilde\sigma=\sigma\pi_X,\qquad
 \widetilde\sigma\iota_X(x)=\iota_X(\sigma x)\quad(x\in X).
\end{equation}
By \eqref{eq:shift-factor} and surjectivity of $\sigma$,
\[
 \widetilde\sigma(\widetilde X)
 \supseteq \widetilde\sigma(\iota_X(X))
 =\iota_X(\sigma(X))=\iota_X(X).
\]
The left-hand side is compact, hence closed in $\widetilde X$.
Density of $\iota_X(X)$ gives $\widetilde\sigma(\widetilde X)=\widetilde X$.

The characteristic functions of the sets $C(u,v)$ from
Subsection~\ref{sec:global} generate Carlsen's diagonal. For the
corresponding Cuntz--Pimsner algebra $\OO_X$, the groupoid realization and amenability in \cite[Section~2.3]{BC} give
\begin{equation}\label{eq:cover-model}
 \OO_X\cong C^*(G_{\widetilde\sigma})\cong C_r^*(G_{\widetilde\sigma}).
\end{equation}

\section{Clopen markers and dynamic asymptotic dimension}\label{sec:upper}
For a minimal homeomorphism of an infinite compact space, Guentner,
Willett and Yu construct two open sets using translates of a set with
disjoint successive translates \cite[Theorem~3.1]{GWY}. For a free
$\Z$-action on a finite-dimensional compact metric space, the dynamic
asymptotic dimension is one \cite[Corollary~3.5]{Pilgrim}.

Let $Y$ and $T$ satisfy the hypotheses of Theorem~\ref{thm:local}.
Fix an arbitrary relatively compact open set $K\subseteq G_T$ and
choose $R\geq1$ as in Lemma~\ref{lem:slices}. We shall construct clopen
$U_0,U_1\subseteq Y$ and compact open subgroupoids $H_0,H_1$ such that
\[
 Y=U_0\cup U_1,\qquad K\cap G_T|_{U_i}\subseteq H_i
 \quad(i=0,1).
\]
For each arrow in $K\cap G_T|_{U_i}$ the endpoints will have a common future
visit to a marker. The difference of their visit times will give its
cocycle.

\subsection{Clopen markers and first visits}
We first obtain a clopen marker in $Y$ by applying the marker lemma
to the natural extension and expressing the resulting clopen set in
one coordinate. The minimum gap between visits gives the cover $Y=U_0\cup U_1$.
The maximum waiting time bounds both exponents needed to represent a
product of arrows within either member of the cover. For the marker
property in noninvertible zero-dimensional systems, see \cite{Down}.

\begin{lem}\label{lem:marker}
Let $T$ be an aperiodic continuous surjection of a compact zero-dimensional
metrizable space $Y$. For each integer $n\geq2$ there is a clopen set
$F\subset Y$ such that
\begin{equation}\label{eq:marker}
 F,T^{-1}F,\ldots,T^{-(n-1)}F\text{ are pairwise disjoint},\qquad
 Y=\bigcup_{j=0}^{2n-2} T^{-j}F .
\end{equation}
\end{lem}
\begin{proof}
Let $T\colon Y\to Y$ be an aperiodic continuous surjection as in
the statement, and fix an arbitrary integer $n\geq2$. Consider its
natural extension $(\widehat Y,\widehat T)$ in \eqref{eq:natural-extension}.
The defining equalities give a closed subset of the compact metrizable space $Y^\Z$, since the diagonal of $Y^2$ is closed. The shift
$\widehat T$ restricts to a homeomorphism with
$(\widehat T^{-1}\widehat y)_j=y_{j-1}$. 

For each $j\in\Z$, write $p_j(\widehat y)=y_j$. Then
$p_j\widehat T(\widehat y)=y_{j+1}=T(p_j(\widehat y))$.
To see that $p_j$ is onto, fix $y\in Y$, set $y_j=y$ and
$y_{j+k}=T^ky$ for $k\geq1$. Recursively choose
$y_{j-k}\in T^{-1}(\{y_{j-k+1}\})$ for each $k\geq1$.
Surjectivity makes each choice possible. The resulting sequence
$\widehat y$ belongs to $\widehat Y$ and satisfies $p_j(\widehat y)=y$.

Since $Y$ has a clopen
base, clopen cylinders form a base in $\widehat Y$. Finally, if
$\widehat T^k\widehat y=\widehat y$ for some $k\geq1$, equivariance
gives $T^kp_0(\widehat y)=p_0(\widehat y)$, contradicting the
aperiodicity of $T$.

By \cite[Lemma~2.1]{DH}, applied to $(\widehat Y,\widehat T)$, there is a
clopen $E\subset\widehat Y$ for which
$\widehat T^{-j}E$, $0\leq j<n$, are disjoint and
$\bigcup_{j=-(n-1)}^{n-1}\widehat T^{-j}E=\widehat Y$. Taking the
inverse image under $\widehat T^{n-1}$ replaces the index $j$ by
$j+n-1$, which ranges from $0$ to $2n-2$. Thus
\begin{equation}\label{eq:extcover}
 \widehat Y=\bigcup_{j=0}^{2n-2}\widehat T^{-j}E .
\end{equation}
For each $\widehat y\in E$ choose a basic clopen cylinder containing
$\widehat y$ and contained in $E$. Since $E$ is closed in the compact
space $\widehat Y$, finitely many of these cylinders cover $E$. Thus
\[
 E=\bigcup_{t=1}^m\ \bigcap_{j\in J_t}p_j^{-1}(C_{t,j})
\]
with $J_t\subset\Z$ finite and $C_{t,j}\subseteq Y$ clopen.
Choose $s\geq0$ so that $-s\leq j$ for every index occurring in
this expression. Then $p_j=T^{j+s}p_{-s}$. Hence $E=p_{-s}^{-1}(F)$,
where
\[
 F=\bigcup_{t=1}^m\ \bigcap_{j\in J_t}(T^{j+s})^{-1}(C_{t,j})
\]
is clopen. Set $P=p_{-s}$. Equivariance gives
$P^{-1}(T^{-j}F)=\widehat T^{-j}E$ for every $j\geq0$. Hence for
$0\leq i<j<n$,
\[
 P^{-1}(T^{-i}F\cap T^{-j}F)
 =\widehat T^{-i}E\cap\widehat T^{-j}E=\varnothing.
\]
Likewise, by \eqref{eq:extcover},
\[
 P^{-1}\!\left(Y\setminus\bigcup_{j=0}^{2n-2}T^{-j}F\right)
 =\widehat Y\setminus\bigcup_{j=0}^{2n-2}\widehat T^{-j}E=\varnothing.
\]
Both assertions in \eqref{eq:marker} follow from the surjectivity of $P$.
\end{proof}
\begin{rem}\label{rem:spacing}
Fix $x\in Y$ and integers $0\leq u<v$ such that $T^ux,T^vx\in F$.
Then $v-u\geq n$. Indeed, if $v-u<n$, then $T^u x$ would lie in
$F\cap T^{-(v-u)}F$, which is empty by \eqref{eq:marker}.
Also, for any integer $a\geq0$, applying the covering in
\eqref{eq:marker} to $T^a x$ gives a visit in $[a,a+2n-2]$.
\end{rem}

Take $n=2R$, choose $F$ as in Lemma~\ref{lem:marker}, and put $M=2n-2$.
For $i=0,1$, set $a_i=iR$ and let $I_i$ be the integer interval
$\{a_i,\ldots,a_i+R-1\}$. Define
\begin{equation}\label{eq:cover}
 U_i=Y\setminus\bigcup_{j\in I_i}T^{-j}F .
\end{equation}
Each $T^{-j}F$ is clopen by continuity of $T^j$, so the finite union
in \eqref{eq:cover} and the complement $U_i$ are clopen. Fix $x\in Y$.
If $x$ belonged to neither $U_0$ nor $U_1$,
there would be $u\in I_0$ and $v\in I_1$ with $T^u x,T^v x\in F$.
Then $1\leq v-u\leq2R-1$, contradicting Remark~\ref{rem:spacing}.
This proves $Y=U_0\cup U_1$.

For each $i$ define two functions on the whole of $Y$ by
\begin{equation}\label{eq:first-visit}
 h_i(x)=\min\{j\geq a_i:T^j x\in F\},\qquad b_i(x)=T^{h_i(x)}x .
\end{equation}
By Remark~\ref{rem:spacing} there is a visit in $[a_i,a_i+M]$, so $a_i\leq h_i(x)\leq a_i+M$. For an integer
$k$ in this range its level set is
\begin{equation}\label{eq:level-set}
 \{h_i=k\}=T^{-k}F\ \cap\
              \bigcap_{j=a_i}^{k-1}(Y\setminus T^{-j}F),
\end{equation}
with the empty intersection equal to $Y$. These finitely many level sets
are clopen. In particular $h_i$ is locally constant, and $b_i$ is
continuous since it agrees with $T^k$ on $\{h_i=k\}$.

\begin{lem}\label{lem:visit}
For $x\in U_i$ and $0\leq p\leq R$ one has
\begin{equation}\label{eq:visit}
 h_i(x)=p+h_i(T^p x),\qquad b_i(x)=b_i(T^p x).
\end{equation}
\end{lem}
\begin{proof}
Fix $i\in\{0,1\}$, $x\in U_i$ and an integer $p$ with $0\leq p\leq R$.
Since $x\in U_i$ and $p\leq R$, we have $T^jx\notin F$ for every
integer $a_i\leq j<a_i+p$. Hence
\[
 \begin{aligned}
 p+h_i(T^px)
 &=\min\{j\geq a_i+p:T^jx\in F\}\\
 &=\min\{j\geq a_i:T^jx\in F\}=h_i(x).
 \end{aligned}
\]
The first equality is the change of variable $j=k+p$ in
\eqref{eq:first-visit}. It follows that
$b_i(T^px)=T^{p+h_i(T^px)}x=T^{h_i(x)}x=b_i(x)$.
\end{proof}

\subsection{Compact open subgroupoids}
On $U_i$, equality of the visit points $b_i(x)$ defines an equivalence
relation. The difference of the visit times determines an arrow for each
pair in this relation.

Fix $i\in\{0,1\}$. Let $x,y\in U_i$ and suppose that
$T^p x=T^q y=z$ for some $p,q\in\{0,\ldots,R\}$.
Applying \eqref{eq:visit} of Lemma~\ref{lem:visit} at $x$ and $y$ gives
\begin{equation}\label{eq:endpoints}
 b_i(x)=b_i(z)=b_i(y),\qquad
 h_i(x)-h_i(y)=(p+h_i(z))-(q+h_i(z))=p-q .
\end{equation}
Equation~\eqref{eq:endpoints} holds even if $z\notin U_i$, because
\eqref{eq:first-visit} defines $h_i$ and $b_i$ on all of $Y$.

\begin{prop}\label{prop:products}
For $i=0,1$, let
\[
 H_i=\{(x,h_i(x)-h_i(y),y):x,y\in U_i,\ b_i(x)=b_i(y)\}.
\]
Then $H_i$ is a compact open subgroupoid of $G_T$ with unit space $U_i$,
and $K\cap G_T|_{U_i}\subseteq H_i$. Consequently $\dad(G_T)\leq1$.
\end{prop}
\begin{proof}
Fix $i\in\{0,1\}$. For $x,y\in U_i$ with $b_i(x)=b_i(y)$, write
$g_{xy}=(x,h_i(x)-h_i(y),y)$. Since
$T^{h_i(x)}x=b_i(x)=b_i(y)=T^{h_i(y)}y$, we have
$g_{xy}\in D_{h_i(x),h_i(y)}\subseteq G_T$. Moreover,
\[
 g_{xx}=(x,0,x),\qquad g_{xy}^{-1}=g_{yx}.
\]
If $g_{xy},g_{yz}\in H_i$, then $b_i(x)=b_i(y)=b_i(z)$ and
\[
 g_{xy}g_{yz}
 =\bigl(x,h_i(x)-h_i(y)+h_i(y)-h_i(z),z\bigr)
 =g_{xz}\in H_i.
\]
Thus $H_i$ is a subgroupoid with unit space $U_i$.

Put $V_{i,k}=U_i\cap\{h_i=k\}$. These sets are clopen by
\eqref{eq:level-set}. We claim that
\begin{equation}\label{eq:compact-subgroupoid}
 H_i=\bigcup_{k,\ell=a_i}^{a_i+M}
 \bigl(D_{k,\ell}\cap r^{-1}(V_{i,k})\cap s^{-1}(V_{i,\ell})\bigr).
\end{equation}
Indeed, fix $x\in V_{i,k}$ and $y\in V_{i,\ell}$. Then
$h_i(x)-h_i(y)=k-\ell$ and
\[
 b_i(x)=b_i(y)\quad\Longleftrightarrow\quad T^k x=T^\ell y
 \quad\Longleftrightarrow\quad (x,k-\ell,y)\in D_{k,\ell}.
\]
The nonempty $V_{i,k}$ partition $U_i$, proving \eqref{eq:compact-subgroupoid}.
Each term of the union is clopen in the compact open set $D_{k,\ell}$
by continuity of $r,s$ and Lemma~\ref{lem:slices}. The union is
finite, so $H_i$ is compact and open in $G_T$.

Now take $g\in K\cap G_T|_{U_i}$. By \eqref{eq:finite-slices}, write
$g=(x,p-q,y)$ with $p,q\leq R$ and $T^p x=T^q y$. Equation
\eqref{eq:endpoints} gives $g=g_{xy}\in H_i$. Since $H_i$ is a
subgroupoid and is closed in the Hausdorff space $G_T$,
\[
 \overline{\langle K\cap G_T|_{U_i}\rangle}\subseteq H_i .
\]
The closure is therefore compact. Since $U_0\cup U_1=Y$ and $K$ was
arbitrary, \eqref{eq:dad-definition} gives $\dad(G_T)\leq1$.
\end{proof}
\begin{rem}\label{rem:products}
Let $g_1,\ldots,g_m\in H_i$ be composable, with $r(g_j)=x_{j-1}$
and $s(g_j)=x_j$. Then $b_i(x_0)=\cdots=b_i(x_m)$, and
\[
 c(g_1\cdots g_m)
 =\sum_{j=1}^m\bigl(h_i(x_{j-1})-h_i(x_j)\bigr)
 =h_i(x_0)-h_i(x_m).
\]
Thus $g_1\cdots g_m\in D_{h_i(x_0),h_i(x_m)}$ and both exponents
are at most $a_i+M\leq 5R-2$, independently of $m$.

For an example within the hypotheses of Theorem~\ref{thm:local},
let $S$ be a two-sided Sturmian shift with shift homeomorphism $\sigma_S$.
Take $T=\sigma_S\times\sigma_2$ on $S\times\{0,1\}^{\N_0}$,
where $\sigma_2$ is the one-sided full shift. This is a surjective local
homeomorphism, and the first coordinate excludes periodic points.
Fix $s\in S$ and $N\geq1$, and put
$x=(s,0^\infty)$ and $y=(s,0^{N-1}1\,0^\infty)$.
Then $c(x,0,y)=0$, whereas $T^kx=T^ky$ exactly when $k\geq N$.
Thus even in this aperiodic system the cocycle alone does not bound
the exponents.
\end{rem}

\begin{rem}\label{rem:borel}
There is also a proof using the Borel coloring of Greb\'ik and Higgins
\cite[Section~5.2]{GH}. Their result applies to the underlying Borel
map because $Y$, with its Borel sets, is a standard Borel space,
$T$ is continuous, and aperiodicity excludes every directed cycle.

Fix an arbitrary relatively compact open $K\subseteq G_T$. Take $R$
from Lemma~\ref{lem:slices}, put $t=2R$ and
$r=4(6t)^2$, and apply Lemma~\ref{lem:marker} with $n=r+1$.
The resulting $F$ is an $r$-forward-independent hitting set by
Remark~\ref{rem:spacing}. The first \emph{positive} visit time
$k(x)=\min\{j\geq1:T^jx\in F\}$ is at most $2n-1$, by applying
\eqref{eq:marker} to $Tx$. Its level sets are clopen by the same
intersection formula as \eqref{eq:level-set}, starting at $1$.
Thus $x\mapsto z(x)=T^{k(x)}x$ is continuous. 

Let $c_F\colon Y\to\{0,1\}$ be the coloring in
\cite[Section~5.2]{GH}. For $k(x)\geq r/2$ its value depends only on
$k(x)$. For $k(x)<r/2$ it depends on $k(x)$ and $c_F(z(x))$.
Since $z(x)\in F$, forward independence gives $k(z(x))>r$.
Thus $c_F(z(x))$ depends only on $k(z(x))$. Both $k$ and $k\circ z$
are locally constant, so the sets $c_F^{-1}(i)$ are clopen.

Within either class $V$, \cite[Proposition~5.6]{GH} bounds by
$L=28t+7$ the $\rho$-diameter of each equivalence class generated by
pairs in $V$ at distance at most $t$.

For each arrow in
$K\cap G_T|_V$, choose a representation with $p,q\leq R$ as in
\eqref{eq:finite-slices}. It gives a walk of length
$p+q\leq t$ between its endpoints. Its inverse has the same property.
Let $g=(x,m,y)$ belong to the subgroupoid generated by these arrows.
For a unit the two endpoints agree. Otherwise, write $g$ as a finite
product of the arrows and their inverses. The successive endpoints
form a chain in $V$ with consecutive distances at most $t$. In either
case $\rho(x,y)\leq L$.

On a shortest path from $x$ to $y$, a backward step
followed by a forward step would immediately retrace the same edge,
because $T$ has a unique value at the intervening vertex. The path
therefore consists of $p$ forward steps followed by $q$ backward
steps, either number possibly zero. At their common vertex we have $T^px=T^qy$, with
$p+q=\rho(x,y)\leq L$. By principality, $g=(x,p-q,y)$. Hence
\[
 \big\langle K\cap G_T|_V\big\rangle
 \subseteq \bigcup_{\substack{p,q\in\N_0\\ p+q\leq L}}D_{p,q}.
\]
The right-hand side is compact by Lemma~\ref{lem:slices}. This proves the compactness in
\eqref{eq:dad-definition} for the two color classes.
\end{rem}

\section{The exact dimension in the aperiodic case}\label{sec:algebra}
Under the hypotheses of Theorem~\ref{thm:local},
Proposition~\ref{prop:products} and \eqref{eq:gwy} give
$\nd C_r^*(G_T)\leq1$. For the reverse inequality it suffices, by
\eqref{eq:af}, to exclude approximate finite-dimensionality.
The following lemma also applies when $T$ has periodic points.

\begin{lem}\label{lem:notAF}
If $Y$ is a nonempty compact zero-dimensional metrizable space and
$T\colon Y\to Y$ is a surjective local homeomorphism, then
$C_r^*(G_T)$ is not AF.
\end{lem}
\begin{proof}
Suppose first that $T$ is noninjective. For $f\in C(Y,\Z)$ put
$(T_*f)(y)=\sum_{Tx=y}f(x)$. To see that $T_*f\in C(Y,\Z)$,
take a finite clopen partition $\mathcal P$ on whose members $T$
is injective and $f$ is constant. Such a partition is obtained by refining
a finite clopen cover, since $T$ is locally injective and $f$ is locally
constant. Each $T(P)$ is compact and open, and
writing $c_P$ for the value of $f$ on $P$, we have
$T_*f=\sum_{P\in\mathcal P}c_P1_{T(P)}$.
Since $Y$ is compact, $1_Y\in C_c(Y,\Z)$.
Surjectivity gives
\[
 ((T_*-\mathrm{id})1_Y)(y)=\#T^{-1}(\{y\})-1\geq0
 \qquad(y\in Y),
\]
with strict inequality at any $y$ with two distinct preimages.
Thus $\operatorname{im}(T_*-\mathrm{id})$ contains a nonzero
nonnegative function. By Lima's criterion \cite[Theorem~2]{Lima},
$C^*(G_T)$ does not embed into an AF algebra. Since $G_T$ is amenable
\cite[Section~5.1]{Lima}, $C_r^*(G_T)=C^*(G_T)$ and hence $C_r^*(G_T)$
is not AF. For the compact topological graph associated to $T$, the
same obstruction follows from \cite[Theorem~6.7]{Schaf}.

Suppose now that $T$ is injective. It is then a homeomorphism.
The map $(x,m,y)\mapsto(-m,y)$ identifies $G_T$ with the transformation
groupoid for the action $k\cdot y=T^k y$. Hence
$C_r^*(G_T)\cong C(Y)\rtimes_\alpha\Z$, where
$\alpha(f)=f\circ T^{-1}$ \cite{Sims}. This crossed product has
nonzero $K_1$ by \cite[Exercise~10.11.1]{Blackadar}. Indeed,
evaluation at any $y\in Y$ sends $[1_{C(Y)}]$ to $1\in K_0(\mathbb C)$,
and unitality of $\alpha$ gives
\[
 0\ne[1_{C(Y)}]\in\ker(1-\alpha_*)=\operatorname{im}\partial
\]
by \eqref{eq:pv}. Since $K_1$ vanishes for AF algebras \cite{RLL},
the assertion follows.
\end{proof}

\begin{proof}[Proof of Theorem~\ref{thm:local}]
Let $Y$ be a nonempty compact zero-dimensional metrizable space and
$T\colon Y\to Y$ an aperiodic surjective local homeomorphism.
By the principality criterion in Subsection~\ref{subsec:groupoid},
$G_T$ is principal. It is locally compact, Hausdorff and \'etale, and
Lemma~\ref{lem:slices} gives second countability. Its unit space is
$Y$, of covering dimension zero. Applying \eqref{eq:gwy} and
Proposition~\ref{prop:products} yields
\begin{equation}\label{eq:bound}
 \nd C_r^*(G_T)\leq\dad(G_T)\leq1 .
\end{equation}
We show that $C_r^*(G_T)$ is separable, as required in \eqref{eq:af}.
Every arrow has an open bisection neighborhood $B$. Since $s(B)$ is
open in the zero-dimensional space $Y$, choose a clopen neighborhood
$C$ of its source contained in $s(B)$. Then $(s|_B)^{-1}(C)$ is a
compact open bisection. Second countability gives a countable subcover $(B_j)_{j\geq1}$ by such bisections.

Fix $0\ne f\in C_c(G_T)$ and choose $B_{j_1},\ldots,B_{j_m}$
covering its compact support. The sets
$W_k=B_{j_k}\setminus\bigcup_{l<k}B_{j_l}$ are compact open and
pairwise disjoint. Since their union contains $\operatorname{supp}f$,
\[
 f=\sum_{k=1}^m f1_{W_k},\qquad
 f1_{W_k}\in C(B_{j_k}),
\]
where each function on $B_{j_k}$ is identified with its extension
by zero.

Fix $j$ and extend any $b\in C(B_j)$ by zero. The convolution $b^*b$
is supported on the units since $B_j^{-1}B_j=s(B_j)$. At $s(g)$ with $g\in B_j$ its value is $|b(g)|^2$,
since the only contributing pair is $(g^{-1},g)$ if $b(g)\ne0$.
It vanishes off $s(B_j)$. The faithful diagonal embedding of Subsection~\ref{subsec:groupoid}
therefore gives $\|b\|_r^2=\|b^*b\|_r=\|b\|_\infty^2$.

For each $j$, $B_j\cong s(B_j)$ is compact metrizable, so
$C(B_j)$ has a countable uniformly dense subset $D_j$. Set
\[
 D=\operatorname{span}_{\mathbb Q(i)}\bigcup_{j\geq1}D_j
 \subseteq C_c(G_T).
\]
Then $D$ is countable. For $f$ as above and $\varepsilon>0$, take
$b_k\in D_{j_k}$ with $\|f1_{W_k}-b_k\|_\infty<\varepsilon/m$.
The sum $\sum_k b_k$ belongs to $D$ and satisfies
\[
 \left\|f-\sum_{k=1}^m b_k\right\|_r
 \leq\sum_{k=1}^m\|f1_{W_k}-b_k\|_\infty<\varepsilon.
\]
It follows that $\overline D^{\|\cdot\|_r}=C_r^*(G_T)$.

By Lemma~\ref{lem:notAF} this algebra
is not AF. Equivalence \eqref{eq:af} now rules out
nuclear dimension zero, so both quantities in \eqref{eq:bound} equal one.
\end{proof}

\begin{proof}[Proof of Corollary~\ref{cor:shift}]
Let $X$ be any nonempty one-sided subshift over a finite alphabet
with $\sigma(X)=X$ and no periodic points. By
Subsection~\ref{subsec:cover}, its canonical cover $\widetilde X$ is
compact, zero-dimensional and metrizable, and $\widetilde\sigma$ is a
surjective local homeomorphism. Fix $\widetilde x\in\widetilde X$ and
an integer $k\geq1$. If $\widetilde\sigma^k\widetilde x=\widetilde x$,
then \eqref{eq:shift-factor} gives
\[
 \sigma^k\pi_X(\widetilde x)
 =\pi_X(\widetilde\sigma^k\widetilde x)=\pi_X(\widetilde x),
\]
contrary to aperiodicity of $X$.
As $X$ is nonempty, so is $\widetilde X$ by surjectivity of $\pi_X$.
Theorem~\ref{thm:local} thus applies to $(\widetilde X,\widetilde\sigma)$,
and \eqref{eq:cover-model} gives $\nd(\OO_X)=1$.
\end{proof}

\begin{ex}\label{ex:fullbranch}
There are surjective aperiodic one-sided subshifts for which
$\Spl(X)=X$. Let $S$ be a one-sided Sturmian subshift associated to an
irrational rotation. Its shift is an infinite minimal system and is
surjective \cite[Section~2]{Brix}. A periodic point in $S$ would have a finite
closed orbit, which by minimality would be all of $S$. Hence $S$ has no
periodic point. Put $X=S\times\{0,1\}^{\N_0}$ with product shift $\sigma_X$. Pairing the letters at each position identifies $X$ with
a closed shift-invariant subset over the product alphabet. Both factors
are surjective, and a periodic point of the product would project to a
periodic point of $S$. Thus $X$ is surjective and aperiodic.

Fix $(u,v)\in X$ and choose a letter $a$ with $au\in S$, using
surjectivity on $S$. Then
\[
 \{(au,0v),(au,1v)\}\subseteq\sigma_X^{-1}(\{(u,v)\}).
\]
The two preimages have distinct initial letters $(a,0)$ and $(a,1)$.
Hence $\Spl(X)=X$, and Corollary~\ref{cor:shift} gives $\nd(\OO_X)=1$.
\end{ex}

\section*{Declaration of AI use}
The author used OpenAI's ChatGPT to assist in editing and organizing the manuscript. The author takes
responsibility for its mathematical content.

\end{document}